\documentclass{amsart}

\usepackage[utf8]{inputenc}
\usepackage{textgreek}
\usepackage{geometry}
\usepackage{amsfonts}
\usepackage{amssymb}
\usepackage{amsmath}
\usepackage{amsthm}
\usepackage{url}
\usepackage{xy}

\usepackage{tikz-cd}
\usepackage{centernot}
\usepackage{mathtools}
\usepackage{ stmaryrd }
\usepackage{spectralsequences}
\usepackage{rotating} 
\usepackage{graphicx} 
\usepackage{adjustbox}

\usepackage[hidelinks]{hyperref}

\newcommand{\Sp}{\mathbb{S}}
\newcommand{\Z}{\mathbb{Z}}
\newcommand{\N}{\mathbb{N}}
\newcommand{\F}{\mathbb{F}}
\newcommand{\E}{\mathbb{E}}
\newcommand{\C}{\mathbb{C}}
\newcommand{\gr}{\mathrm{gr^*_{\text{mot}}}}
\newcommand{\fil}{\mathrm{fil_*^{\text{mot}}}}

\theoremstyle{plain}
\newtheorem{theorem}{Theorem}[section]
\newtheorem{lemma}[theorem]{Lemma}
\newtheorem{corollary}[theorem]{Corollary}
\newtheorem{proposition}[theorem]{Proposition}

\theoremstyle{definition}

\newtheorem*{conv}{Convention}
\newtheorem*{cons}{Construction}
\newtheorem*{remark}{Remark}
\newtheorem*{theorem*}{Theorem}

\begin{document}
 
\theoremstyle{definition}
\title{The mod $(p,v_1)$ syntomic cohomology of $ku$}
\author{Dominik Schrimpel}
\email{schrimpel@math.univ-paris13.fr}
\address{LAGA, Universit\'e Sorbonne Paris Nord,
Villetaneuse, France}

\begin{abstract}
We compute the mod $(p,v_1)$ syntomic cohomology of the connective complex $K$-theory spectrum $ku$ at all odd primes, providing an alternative approach to Ausoni's computation at primes $p\geq 5$. We show that the corresponding motivic spectral sequence converging to $V(1)_*TC(ku)$ collapses at the $E_2$-page. As an application, we determine the mod $(3,v_1)$ homotopy groups of the algebraic $K$-theory of $3$-completed $ku$, extending Ausoni's computation to the previously unresolved case $p=3$.
\end{abstract}



\setcounter{tocdepth}{2}

\maketitle
\tableofcontents

\section*{Introduction}

The algebraic $K$-theory of commutative ring spectra exhibits a chromatic redshift. A fundamental example is provided by the connective complex $K$-theory spectrum $ku$. For primes $p\geq 5$, Ausoni \cite{Ausoni_10} computed the mod $(p,v_1)$ homotopy groups of its algebraic $K$-theory, exhibiting a higher Bott element $b_1$ of degree $2p+2$ satisfying the relation $b_1^{p-1}=-v_2$. Up to a finite torsion summand, these homotopy groups form a finitely generated free module over the polynomial algebra $\F_p[b_1]$. The prime $p=3$, however, remained inaccessible to these methods due to the lack of a multiplicative structure on the Smith-Toda complex $V(1)$.

The development of the motivic filtration on $THH$ and $TC$ by Hahn-Raksit-Wilson \cite{Hahn_Raksit_Wilson_22}, together with the description of cyclotomic spectra by Nikolaus-Scholze \cite{TC_Nikolaus_Scholze_18}, provides a new framework for approaching such computations. In particular, Hahn-Raksit-Wilson demonstrate the computational strength of the motivic filtration by determining the mod $(p,v_1)$ syntomic cohomology of the Adams summand $\ell$ at all primes, recovering and extending the earlier calculations of Ausoni and Rognes \cite{Ausoni_02}.

In this paper, we pursue a similar approach for connective complex $K$-theory. We compute the mod $(p,v_1)$ syntomic cohomology of $ku$ at all odd primes, recovering Ausoni's calculation for $p\geq 5$ and extending it to the previously unresolved case $p=3$. The motivic filtration not only allows us to circumvent the difficulties arising from the absence of a ring structure on $V(1)$ at $p=3$, but also refines the classical computation by equipping the homotopy groups with Adams weights. Furthermore, we obtain an independent derivation of the higher Bott relation by detecting the corresponding multiplicative extension in the relative $MU$-cobar complex of $TC^{-}(ku)$.

Our main results are the following.

\begin{theorem*}[Theorem \ref{v_2bocksteinTC(ku)} and Corollary \ref{motivicsscollapseTC}]
    The $v_2$-Bockstein spectral sequence computing the mod $(p,v_1)$ syntomic cohomology of $ku$ collapses. Furthermore, the corresponding motivic spectral sequence collapses at the $E_2$-page. There is a multiplicative extension of the form $v_2=-\alpha_0 b_1^{p-1}$, for some $\alpha_0\in\F_p^{\times}$. Thus $\text{gr}_{mot}^* V(1)_*TC(ku)$ is a finitely generated $\F_p[b_1]$-module isomorphic to
    \begin{align}
        &\F_p[b_1]\otimes \Lambda(\lambda_1,a_1,\partial) \nonumber\\
        &\oplus \F_p[b_1]\otimes \Lambda(a_1)\otimes \{t^i\lambda_1\text{ }|\text{ }0<i<p\} \nonumber\\
        &\oplus \F_p[b_1]\otimes \Lambda(\lambda_1)\otimes \{u^i du,\, t^{p^2-p} b_1^{p-2}a_1\text{ }|\text{ }0\leq i<p-2\}\nonumber
    \end{align}
\end{theorem*}
\begin{figure}[htbp]
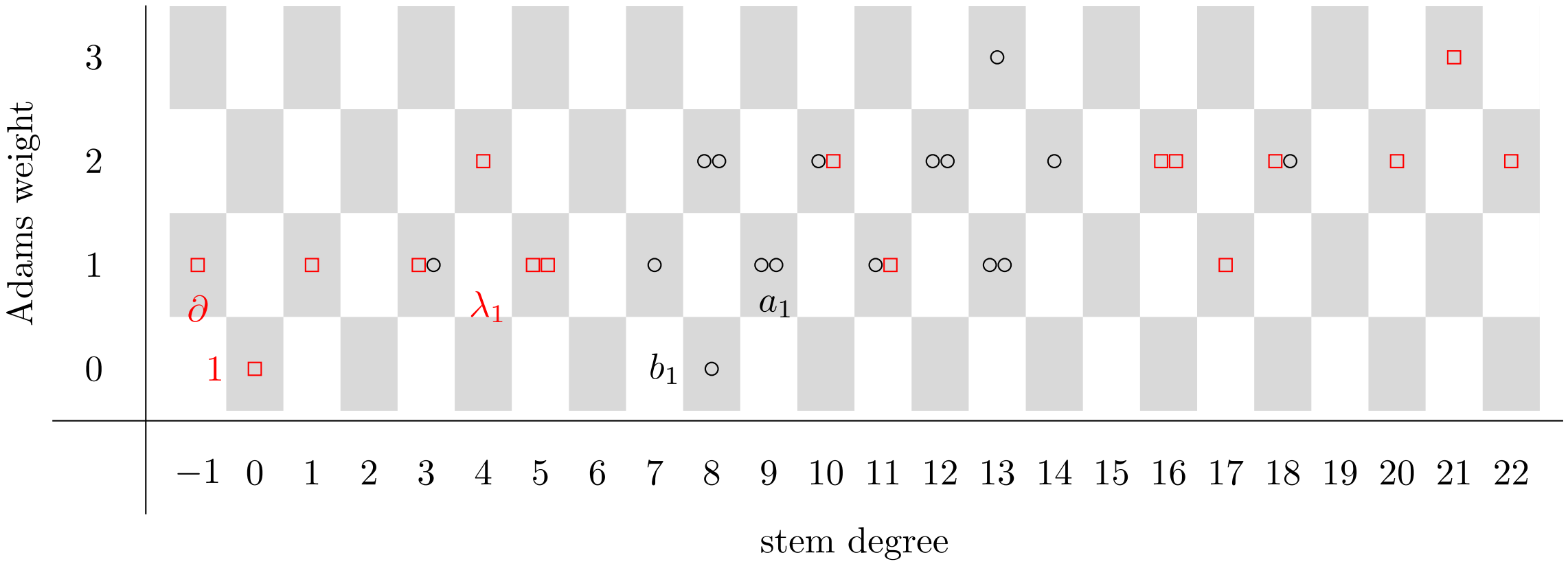

    \centering
        \begin{sseqdata}[
            name = V2TCku,
            x range={-1}{22}, 
            y range={0}{3},
            xscale = 0.55,
            yscale = 1,
            x label = {stem degree},
            y label = {Adams weight}
        ]
            \class["1" left, red, rectangle](0,0)

            \class[red, rectangle](1,1)
            \class(10,2)
            \class(9,1)
            \class[red, rectangle](18,2)

            \class[red, rectangle](3,1)
            \class(12,2)
            \class(11,1)
            \class[red, rectangle](20,2)

            \class["b_1" left](8,0)
            \class["a_1" below](9,1)
            \class[red, rectangle](17,1)

            \class[ "\partial" below, red, rectangle](-1,1)
            \class[red, rectangle](4,2)
            \class(13,3)
            \class(12,2)

            \class(8,2)
            \class[red, rectangle](16,2)
            \class[red, rectangle](21,3)
            \class(7,1)

            \class["\lambda_1" below left, red, rectangle](5,1)
            \class(14,2)
            \class(13,1)
            \class[red, rectangle](22,2)

            \class(3,1)
            \class[red, rectangle](11,1)
            \class(8,2)
            \class[red, rectangle](16,2)

            \class[red, rectangle](5,1)
            \class(13,1)
            \class[red, rectangle](10,2)
            \class(18,2)
            
        \end{sseqdata}%
        \printpage[name = V2TCku, grid = chess]%
    \caption{$\gr V(2)_*\text{TC}(ku)$ for $p=3$. Red rectangular dots correspond to the classes in the image of the natural map from $\gr V(2)_*TC(\ell)$.}
    \label{grV(2)TC(ku)}
\end{figure}

The Adams-weight distribution of the classes causes the motivic spectral sequence converging to $V(1)_*TC(ku)$ to collapse, as in the case of the Adams summand in \cite{Hahn_Raksit_Wilson_22}. At the prime $3$, the resulting homotopy groups admit a description as a free $\F_3[b_1^{18}]$-module, with periodicity induced by the $v_2^9$-self-map of $V(1)$.

Finally, combining our computation with the Dundas-Goodwillie-McCarthy theorem \cite{dundas_goodwillie_mccarthy}, we determine the mod $(3,v_1)$ homotopy groups of the algebraic $K$-theory of $3$-completed $ku$, extending Ausoni's computation to the remaining odd prime. At the prime $2$, the corresponding syntomic cohomology calculation is already covered by \cite{Hahn_Raksit_Wilson_22}, since the Adams summand coincides with the $2$-local connective complex $K$-theory.

\subsection*{Outline}
In Section \ref{thesetup}, we establish the relevant $MU$-algebra structures and the corresponding motivic filtration. In Section \ref{computationofgrmotTHH(ku,fp)}, we compute the motivic homotopy groups of $THH(ku,\F_p)$ using the $\F_p$-descent spectral sequence as in \cite{Hahn_Wilson_2020}, and identify their representatives in the relative cobar complex. In Section \ref{computationofgrmoV(1)THH(ku)}, we pass to mod $(p,v_1)$ coefficients using the Brun spectral sequence. Sections \ref{usefulisomorphismandV(1)THHtCp(ku)} and \ref{determiningV(2)TC-(ku)fromV(2)TP(ku)} using the analogue of the useful isomorphism of \cite{Hahn_Raksit_Wilson_22}, determine the motivic homotopy groups of $TC^{-}(ku)$ and $TP(ku)$. Finally, in Section \ref{computationofV(2)TC(ku)}, we compute the syntomic cohomology of $ku$, resolve the higher Bott multiplicative extension, and derive the consequences for the homotopy groups of $TC(ku)$ and algebraic $K$-theory.

\subsection*{Acknowledgements}
I thank Christian Ausoni for suggesting this project and
for his generous mathematical support throughout its
development. I also thank John Rognes and Achim Krause
for their comments during my research visit at the
University of Oslo.

\subsubsection*{AI Statement}
Generative AI tools were used to assist with language
editing, organisation, and the checking of mathematical
calculations and bibliographic references. All the mathematical statements, proofs, and references were created by the author.

\section{The set up}
\label{thesetup}

The goal of this section is to define the spectra of interest, their properties as commutative ring spectra, and the maps between them. We set up $\mathbb{E}_{\infty}$-maps $MU\rightarrow ku$ and $MU\rightarrow \ell$, the former by lifting the canonical complex orientation map to an $\mathbb{E}_\infty$-ring map, as carried out in \cite{Joachim_2004}, and the latter by establishing the existence of such a map via an obstruction argument in Proposition 6.2.1 of \cite{Hahn_Raksit_Wilson_22}, based on similar arguments in \cite{HahnYuan2020}. These maps are shown to be quasiregular quotients, thus inducing motivic filtrations as defined in \cite{Hahn_Raksit_Wilson_22}.

\begin{proposition}
    The map $MU\rightarrow \ell$ is $\mathbb{E_{\infty}}$ and a quasiregular quotient.
\end{proposition}
\begin{proof}
    Following Proposition 6.2.1 in \cite{Hahn_Raksit_Wilson_22}, the map $MU\rightarrow\ell$ admits an $\mathbb{E}_{\infty}$ structure if and only if the corresponding map $\Sigma^2ku\rightarrow \Sigma gl_1(\ell)$ is null homotopic, see \cite{Ando_Blumberg_Gepner_Hopkins_Rezk2014} and its reformulation in \cite{HahnYuan2020} for details. Since $\Sigma^2 ku$ is $2$-connective, the map factors through $\Sigma^2 ku\rightarrow \tau_{\geq 2}\Sigma gl_1(\ell)$. The spectra $\tau_{\geq 2}\Sigma gl_1(\ell)$ and $\Sigma^{2p-1}\ell$ have equivalent homotopy groups, and this equivalence can be lifted to a $p$-adic equivalence using Theorems $1.1$ and $1.2$ in \cite{JongwonLee24}. The result follows, since $ku^{\wedge}_p$ splits as a direct sum of even suspensions of $\ell$, none of whose summands admits a non-zero map to $\Sigma^{2p-1}\ell$.

To show that this map is a quasiregular quotient, i.e. that $MU^{\wedge}_p\rightarrow \ell$ is surjective and has cotangent complex of Tor-amplitude contained in $[0,1]$, we again follow Proposition 6.2.1 of \cite{Hahn_Raksit_Wilson_22}. Recall that the homotopy algebra of $p$-completed $MU$ is $ \mathbb Z_{p}[x_1,x_2,\ldots]$ with $|x_i|=2i$. The polynomial generators $x_i$ are not canonical, they may be modified by adding decomposable elements of the same degree. We use this freedom to choose generators adapted to the map
$MU^{\wedge}_{p}\rightarrow \ell$. 

Recall that modulo $p$ and the lower generators $x_1,\ldots,x_{p-2}$, the class $v_1$ is represented, up to multiplication by a unit in $\F_p^\times$, by $x_{p-1}$. Equivalently, a $p$-adic lift of the chromatic class $v_1$ can be chosen in $MU^{\wedge}_{p}$ of the form $x_{p-1}+(\text{decomposable terms})$. We choose such a lift as our polynomial generator $x_{p-1}$, normalized so that its image under $MU^{\wedge}_{p}\rightarrow\ell$ is the chosen generator $v_1\in \pi_{2p-2}\ell$.

For $0<i<p-1$, we have $\pi_{2i}\ell=0$, and hence $x_i\mapsto 0$. More generally, since $\pi_*\ell\cong \Z_{p}[v_1]$ the image of $x_i$ is zero unless $i$ is divisible by $(p-1)$. If $i=k(p-1)$ for some $k$, then necessarilly $x_{k(p-1)}\mapsto \beta_k v_1^k$ for some $\beta_k\in\Z_{p}$. For $k\geq 2$, we may replace $x_{k(p-1)}$ by $x_{k(p-1)}-\beta_k x_{p-1}^k$. Since $x_{p-1}^k$ is decomposable, this is again a valid change of polynomial generators, and the new generator maps to zero in $\ell$. We continue to denote these modified generators by $x_i$. Thus we may choose the generators so that $x_{p-1}\mapsto v_1$ and $x_i\mapsto 0\text{, for }(i\neq p-1)$. In particular, the map $MU^{\wedge}_{p}\to\ell$ is surjective.    
\end{proof}

\begin{proposition}
The map $MU\rightarrow ku$ is $\mathbb{E_{\infty}}$ and a quasiregular quotient.
\end{proposition}
\begin{proof}

We now consider the map $ MU\longrightarrow ku $ and show that, after $p$-completion, it admits an $\E_\infty$-refinement and is a quasiregular quotient. 
We equip $ku$ with its standard complex orientation $MU\longrightarrow ku$,
which admits an $\E_\infty$-refinement by \cite{Joachim_2004}, see also Section 3.2 in \cite{Jongwon_Lee_22}. After $p$-completion we obtain an $\E_\infty$-map $MU_p^\wedge\longrightarrow ku_p^\wedge$. We choose the polynomial generator $x_1\in\pi_2MU_p^\wedge$ so that $x_1\mapsto u$, where $u\in\pi_2ku_p^\wedge$ is the Bott class.

It remains to choose the polynomial generators of $MU^{\wedge}_{p}$ so that the map to $ku^{\wedge}_p$ is a quasiregular quotient. With the above normalization of $x_{p-1}$, its image in $ku_p^\wedge$ is a $p$-adic unit multiple of $u^{p-1}$,
\begin{equation}
x_{p-1}\mapsto \epsilon u^{p-1},
\text{  }\epsilon\in\Z_p^\times\nonumber
\end{equation}

After rescaling the choice of $v_1$, we may normalize so that $\epsilon=1$. We then define 
\begin{equation}
    y_{p-1}:=x_{p-1}-x_1^{p-1} \nonumber
\end{equation}
Since $x_1\mapsto u$, we obtain $y_{p-1}\mapsto 0$ in $\pi_*(ku_p^\wedge)$. On the other hand, $x_1$ has degree $2$, while
$\pi_2\ell=0$, so $x_1\mapsto0$ under $MU^{\wedge}_{p}\rightarrow\ell$.  Consequently, $y_{p-1}\mapsto v_1$ under $MU^{\wedge}_{p}\to\ell$. For the remaining generators, its image is a scalar multiple of $u^k$, say the scalar is $\beta_k$. We therefore replace $x_{k}$ by a suitable linear combination $x_{k}-\beta_k x_1^{k}$, so that its image in $ku_p^\wedge$ is zero. Since the correction term is decomposable for $k\geq2$, this again gives a valid change of polynomial generators.

Thus, after such change of polynomial generators, we obtain the maps from $MU_p^{\wedge}$ to $\ell$ and $ku_{p}^\wedge$ have the desired form. In particular, both coefficient maps are surjective, and the quasiregular quotient property follows from Proposition 6.2.1 of \cite{Hahn_Raksit_Wilson_22}.
\end{proof}
\begin{remark}
    Note that the chosen $MU$-algebra structure of $\ell$ and $ku$ is not compatible with the inclusion $\ell\rightarrow ku$ mapping $v_1$ to $u^{p-1}$. Indeed the class $x_1$ mapping to $u$ in $ku$, maps to $0$ in $\ell$. So the diagram below does not commute,
    
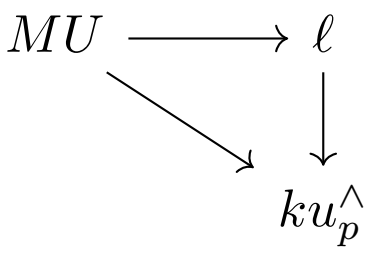
\begin{equation*}
        \begin{tikzcd}
MU \arrow[r] \arrow[rd] & \ell \arrow[d] \\
                        & ku^{\wedge}_p
\end{tikzcd}
    \end{equation*}
    In particular, we will not attempt to identify the relative cobar complexes for $\ell$ and $ku$ by taking $\F_p^\times$-homotopy fixed points. This, however, only concerns the $MU$-cobar presentation of motivic filtration via the Novikov descent in Corollary 2.2.21 \cite{Hahn_Raksit_Wilson_22}. The motivic filtration itself is functorial in $\E_\infty$-rings, so the Adams operations still act on the filtered object $\fil THH(ku)$.
\end{remark}

\section{Computation of \texorpdfstring{$\gr THH(ku,\F_p)$}{grTHH(ku,Fp)}}
\label{computationofgrmotTHH(ku,fp)}
We begin with computation of $THH(ku,\F_p)$ using $\F_p$-Adams spectral sequence of $ku$ different from the usual way via B\"okstedt spectral sequence. Then we equip it with the motivic filtration.
\begin{theorem}
For $p\geq 3$, there is an $\F_p$-module isomorphism
    \begin{equation*}
        THH_*(ku,\F_p)\cong \F_p[\mu_1]\otimes \Lambda(\lambda_1,du)
    \end{equation*}
    with $\mu_1$, $\lambda_1$, and $du$ in degrees $2p$, $2p-1$, and $3$, respectively.
\end{theorem}
\begin{proof}
     We use the descent spectral sequence as defined in Hahn-Wilson's \cite{Hahn_Wilson_2020} in Appendix C.2-5 . We consider the cobar/Amitus complex used in computing the $\F_p$-Adams spectral sequence $\{ku\otimes_{\Sp}\F_p^{\otimes(\bullet+1)}\}_{\bullet\in\N}$. Applying the Whitehead filtration and totalisation yields a filtered spectrum 
     \begin{equation*}
         \left\{\text{lim}_{\Delta}\left(\tau_{\geq *}ku\otimes_{\Sp}\F_p^{\otimes(\bullet+1)}\right)\right\}_{*\in\N}
     \end{equation*}
     which converges to $ku^{\wedge}_p$. To this we apply $THH$.
    \begin{equation*}
       THH\left(\text{lim}_{\Delta}\left(\tau_{\geq *}\left((ku\otimes\F_p^{\otimes(\bullet+1)})\right)\right)\right)
    \end{equation*}
    This is a complete filtration with colimit $THH(ku)^{\wedge}_p\cong THH(ku^{\wedge}_p)^{\wedge}_p$, see Proposition C.5.4. in \cite{Hahn_Wilson_2020}). Due to the implicit d\'ecalage operation, the associated graded is reindexed to be the $E_2$-page, see Remark A.2.3. \cite{Hahn_Wilson_2020}, and its algebraic form is thus,
    \begin{equation*}
        THH_*(Ext_{A_*}^{s,t}(\F_p,H_*(ku,\F_p)))\implies THH_{t-s}(ku)^{\wedge}_p.
    \end{equation*}

    The $\F_p$-homology of $ku$ is $H_*(\ell,\F_p)\otimes P_{p-1}(\tilde{u})$, see Theorem 2.5 in \cite{Ausoni_05}. The argument of $THH_*$ above is thus $\F_p[v_0,v_1]\otimes P_{p-1}(\tilde{u})$, where $v_0=[\tilde{\tau}_0]$ and $v_1=[\tilde{\tau}_1]$ homology classes lie in bidegrees $(0,1)$ and $(2p-2,1)$, respectively given by (stem, Ext-weight). The class $\tilde{u}$ detecting the Bott class has bidegree $(2,0)$, and there is a multiplicative extension $u^{p-1}=v_1$, detected via the Adams splitting. So,
    \begin{equation*}
        THH_*(\F_p[v_0,v_1]\otimes P_{p-1}(\tilde{u}))
    \end{equation*}
    Note, $THH(ku,\F_p)\cong THH(ku)\otimes_{ku}\F_p$, so the actual spectral sequence we wish to compute has the form
    \begin{equation*}
        \pi_s\left(THH(Ext_{A_*}^{s,t}(\F_p,H_*(ku,\F_p)))\otimes_{Ext_{A_*}^{s,t}(\F_p,H_*(ku,\F_p))}\F_p\right)\implies \pi_{t-s}\left(THH(ku)\otimes_{ku}\F_p\right)
    \end{equation*}
    So,
    \begin{align}
    \label{THH(E_2ASSku)}
        THH_*(&\F_p[v_0,v_1]\otimes P_{p-1}(\tilde{u}))\otimes_{\F_p[v_0,v_1]\otimes P_{p-1}(\tilde{u})}\F_p\nonumber\\ &\cong\pi_*\left(THH(\F_p)\otimes_{\F_p}HH(\F_p[v_0])\otimes_{\F_p}HH(\F_p[v_1])\otimes_{\F_p} HH(P_{p-1}(\tilde{u}))\right)\otimes_{\F_p[v_0,v_1]\otimes P_{p-1}(\tilde{u})}\F_p\\
        &\cong THH_*(\F_p)\otimes_{\F_p}HH_*(\F_p[v_0])\otimes_{\F_p}HH_*(\F_p[v_1])\otimes_{\F_p}HH_*(P_{p-1}(\tilde{u}))\otimes_{\F_p[v_0,v_1]\otimes P_{p-1}(\tilde{u})}\F_p\nonumber
    \end{align}
    Applying the $d$ operator shifts the stem degree by $1$. By the HKR theorem, $HH_*(\F_p[v_0,v_1])\cong \F_p[v_0,v_1]\otimes\Lambda(dv_0,dv_1)$, with bidegrees $|dv_0|=(1,1)$ and $|dv_1|=(2p-1,1)$. It remains to study $HH_*(P_{p-1}(\tilde{u}))$. Consider the quasi-isomorphism $P_{p-1}(\tilde{u})\sim(\F_p[\tilde{u}]\otimes\Lambda(z),\partial(z)=\tilde{u}^{p-1})$ of differential graded algebras, to which we apply the HKR theorem. Since its Hochschild homology is well-defined, $\partial$ commutes with the cyclic bar differential, giving an isomorphism
    \begin{align}
       HH_*(P_{p-1}(\tilde{u}))&\cong\left( HH_*(\F_p[\tilde{u}]\otimes\Lambda(z)),HH_*(\partial)\right) \nonumber\\
       &\cong\left( HH_*(\F_p[\tilde{u}])\otimes HH_*(\Lambda(z)),HH_*(\partial)\right) \nonumber\\
       &\cong \left(\F_p[\tilde{u}]\otimes\Lambda(d\tilde{u})\otimes\Lambda(z)\otimes\Gamma(dz),HH_*(\partial)\right)\nonumber
    \end{align}
    Evaluating $HH(\partial)$ on $0$-simplices recovers $\partial$, extending via the $d$-operator yields the differential $\partial$ together with its action on higher divided powers:
    \begin{align}
        HH_*(P_{p-1}(\tilde{u}))&\cong \left(P_{p-1}(\tilde{u})\otimes \Lambda(d\tilde{u})\otimes \Gamma(dz), \partial \right),\nonumber\\
        d\tilde{u} &\xmapsto{\partial} 0, \nonumber\\
        dz&\xmapsto{\partial} (p-1)\tilde{u}^{p-2}d\tilde{u}, \nonumber\\
        \label{diffgamma_pdz}\gamma_pdz&\xmapsto {\partial} (p-1)(dz)^{p-1}\tilde{u}^{p-2}d\tilde{u}, \quad \ldots\nonumber
    \end{align}
    One sees that the target of $\partial$ vanishes upon modding out $\tilde{u}$. The remaining classes have bidegrees $|d\tilde{u}|=(3,0)$ and $|dz|=(2p,0)$, and so the $E_2$-page in (\ref{THH(E_2ASSku)}) is
    \begin{equation*}            \F_p[x]\otimes\Lambda(dv_0,dv_1)\otimes\Lambda(d\tilde{u})\otimes\Gamma(dz)
    \end{equation*}
    where $x$ is the B\"okstedt class of bidegree $(2,0)$, represented as $\sigma^2p$ in \cite{Bokstedt_THH_Z/p_Z} or $\mu_0$ in \cite{Ausoni_10}. There are two differentials detected from $THH_*(\ell,\F_p)$, given by $d_2(x)=dv_0$ and $d_{2p}(x^p)=dv_1$. For bidegree reason $d\tilde{u}$ is a permanent cycle. 
    
    Ausoni in \cite[Lemma~6.2]{Ausoni_05}, proves that on $\F_p$-homology of $THH(ku,\Z_p)$ there is a mod $p$ primary Bockstein $\beta(y)\text{ }\dot{=}\text{ }\sigma\tilde{\xi}_1$, where $y$ is the generator of the divided power algebra. Then in Lemmas 6.5 and 6.6, he shows multiplicative extension $y^p=[\sigma\tilde{\tau_2}]$ and that $[\sigma\tilde{\xi}_2]$ is a boundary. There is an inclusion of $A_*$-coaction primitives $THH_*(ku,\F_p)\hookrightarrow H_*(THH(ku,\Z_p),\F_p)$, where $\mu_1 \mapsto [y]-\tilde{\tau}_0[\sigma\tilde\xi_1]$, and $\lambda_1\mapsto [\sigma\tilde{\xi}_1]$.
    
    By dimension argument, the only class in the $E_2$-page in degree the same as $\mu_1$ is $dz$, since we know that $x^p$ is a boundary. The divided power structure forces $(dz)^p$ to be zero, so there is a multiplicative extension, $(dz)^{p}=x^{p^2}$, at the abutment detecting $\mu_1^p=\mu_2$. Similarly, $[\sigma\tilde{\xi}_2]$ is a boundary, so the abutment in degree $2p^2-1$ is generated only by $\mu_1^{p-1}\lambda_1$, which is detected by $dz^{p-1}\lambda_1$, forcing the class $x^{p(p-1)}dv_1$ in the same place to be a boundary. This determines a differential $d_{2p}(\gamma_pdz)=x^{p(p-1)}dv_1$, which we can extend along higher divided powers. 
    
    Evaluating the differentials, we obtain the next $E_{2p+1}$-page after which the spectral sequence collapses. 
    \begin{equation*}
    \F_p[x^{p^2}]\otimes \Lambda(x^{p-1}dv_0,d\tilde{u})\otimes P_{p}(dz).
    \end{equation*}
    The bidegrees are $|x^{p^2}|=(2p^2,0)$, and $|x^{p-1}dv_0|=(2p-1,1)$, $|d\tilde{u}|=(3,0)$, $|dz|=(2p,0)$.
\end{proof}

\begin{remark}
    Recall that $\mu_1=x^p$, where $x$ is the Bökstedt class generator in $\pi_2THH(\F_p)$. A similar filtration applies to $\Z_p$, yielding the homotopy groups of $THH_*(\Z_p,\F_p)$ via the differential $d_2(x)=dv_0$. Also, $THH_*(\ell,\F_p)$ can be done in a similar way.
\end{remark}

We turn to the motivic filtration as defined by Hahn, Raksit, and Wilson in \cite{Hahn_Raksit_Wilson_22}, compute its associated graded, and show that it collapses to the $THH_*(ku,\F_p)$ computed above. Recall that the motivic filtration is the totalisation of the double-speed Whitehead filtration of the descent $THH(ku)\rightarrow THH(ku/MU)$:
\begin{equation*}
    \fil THH(ku)\cong\text{lim}_{\Delta}\left(\tau_{\geq 2*}\left( THH(ku/MU^{\otimes (\bullet+1}))\right)\right).
\end{equation*}

\begin{cons}
We recall the computation of the homotopy groups of the terms $THH(ku/MU^{\otimes\bullet+1})$ appearing in the cobar complex of the motivic filtration. The general computation is carried out in Section 3 of \cite{Angeltveit_08} and, for $MU$, in Section 2.4 of \cite{Hahn_Raksit_Wilson_22}.

Note that the quasiregular quotient $MU\rightarrow ku$ was defined on $\pi_*$ by mapping $x_1$ to $u$ and all other generators to zero. Starting with the computation $ku\otimes_{MU} ku$, (defined as $\mathcal{U}_1^{MU}(ku)$ in Section 2.2. of \cite{Hahn_Wilson_2020}). There is the Tor spectral sequence with $E_2$-page
\begin{equation*}
    \Z_p[x_1]\otimes^{\mathbb{L}}_{\Z_p[x_1,x_2,...]}\Z_p[x_1]\cong \Lambda_{ku_*}(\sigma x_2,\sigma x_3,...).
\end{equation*}
This collapses with no multiplicative extensions, see Proposition 3.6 of \cite{Angeltveit_08}. The bidegrees are $|\sigma x_i|=(|x_i|,1)$ and $|x_i|=(|x_i|,0)$ in (stem, Ext-degree) bidegree. The next step is to lift to $(\mathcal{U}_2^{MU}(ku)=)ku\otimes_{\mathcal{U}_{1}^{MU}(ku)}ku$, which is equivalent to $THH(ku/MU)$ as $\E_\infty$-ring spectra. Again using the Tor spectral sequence, the $E_2$-page is
\begin{equation}
\label{torfilTHH(ku/MU)}
    \Z_p[x_1]\otimes^{\mathbb{L}}_{\Lambda_{\Z_p[x_1]}(\sigma x_2,...)}\Z_p[x_1]\cong \Gamma_{ku_*}(\sigma^2 x_2,...).
\end{equation}
The bidegrees are $|\sigma^2x_i|=(2i,2)$, and this spectral sequence collapses, possibly with multiplicative extensions, which are discussed in Section 2.5 of \cite{Hahn_Wilson_2020}. The authors first compute the homotopy groups $\mathcal{U}_2^{MU}(\F_p)\cong_{\mathbb{E}_1}THH(\F_p/MU)$ and use Dyer-Lashof operations to resolve the multiplicative extensions. There is then a surjective map
\begin{align*}
    \F_p[\gamma_{p^i}(\sigma^2 v_0)\text{ }|\text{ }i\geq 0]\otimes \F_p \frac{[\gamma_{p^i}(\sigma^2 x_j)\text{ }|\text{ } \text{for }i,j\geq 0]}{\{\gamma_{p^i}(\sigma^2 x_j)^p\sim \gamma_{p^i}(\sigma^2 x_{pj+p-1})\text{ }|\text{ }i,j\geq 0\}}\longrightarrow& \Gamma_{ku_*}(\sigma^2 x_2,...)/(p,u)\\
    &\cong \Gamma_{\F_p}(\sigma^2 x_2,...)\nonumber
\end{align*}
The source is the homotopy groups of $THH(\F_p/MU)$, a polynomial algebra concentrated in even degrees, and the target is $THH(ku/MU,\F_p)$. Surjectivity follows by matching the generators. There is a multiplicative extension $\sigma^2v_1=(\sigma^2v_0)^p$ determined from $\F_p$. Hence,
\begin{align}
\label{THH(kuMUFp)}
    &THH_*(ku/MU,\F_p)\cong\nonumber\\
    &\F_p[\gamma_{p^i}(\sigma^2 v_1)\text{ }|\text{ }i\geq 0]\otimes \F_p \frac{[\gamma_{p^i}(\sigma^2 x_j)\text{ }|\text{ } \text{for }i,j\geq 0\text{ and }j\neq p^k-1]}{\{\gamma_{p^i}(\sigma^2 x_j)^p\sim \gamma_{p^i}(\sigma^2 x_{pj+p-1})\text{ }|\text{ }i,j\geq 0\text{ and }j\neq p^k-1\}}.
\end{align}
\end{cons}
\begin{remark}
    It is also essential to understand the above in terms of Hopf comodule structure. We follow the ideas of Section 3.2 in \cite{Jongwon_Lee_22}. The algebra $\pi_*(MU\otimes _{THH(MU)}MU)=\Gamma_{MU_*}(\sigma^2b_1,\ldots)$, computed similarly as above, carries the structure of a Hopf algebroid over $MU_*$, induced from the Hopf algebroid structure of $(MU_*,MU_*MU)$. Moreover, $THH_*(ku/MU)$ is a Hopf comodule over it, with associated comodule map
    \begin{equation*}
        \Psi:  THH_*(ku/MU)\rightarrow THH_*(ku/MU)\otimes \Gamma_{MU_*}(\sigma^2b_1,\ldots).
    \end{equation*}
    The first two terms of the cobar diagram of the motivic filtration are
    \begin{equation*}
        THH(ku/MU)\rightrightarrows THH(ku/MU^{\otimes2})=THH(ku/MU)\otimes_{MU} \left(MU\otimes_{THH(MU)}MU\right),
    \end{equation*}
    and the two maps are the right and left units, corresponding to $\Psi$ and the identity. Hence, the $d_0$ differential in the motivic spectral sequence equates to $\Psi-\mathrm{Id}$.
\end{remark}
\begin{theorem}
The motivic spectral sequence collapses, giving an isomorphism of homotopy groups
\begin{equation*}
    \gr THH_*(ku,\F_p)\cong THH_*(ku,\F_p).
\end{equation*}
\begin{conv}
    From now for the motivic filtration, we use the bidegree notation used in \cite{Hahn_Raksit_Wilson_22} given by (stem, Adams weight), where class in $\pi_n\text{gr}^f_{\text{mot}}$ has Adams weight $2f-n$.
\end{conv}
\end{theorem}
\begin{proof}
    We follow the ideas described by Angelini-Knoll, Hahn, and Wilson in Section 2.2 of \cite{Angelini-Knoll_2025}, viewing the motivic filtration of $THH(ku,\F_p)$ as an $\F_p$-module.
    \begin{align*}
        THH(ku/MU^{\otimes (\bullet+1)},\F_p)&\cong THH(ku,\F_p)\otimes _{THH(MU)^{\otimes (\bullet+1)}}MU^{\otimes (\bullet +1)} \\
        &=THH(ku,\F_p)\otimes_{\F_p} \F_p\otimes _{THH(MU)^{\otimes (\bullet+1)}}MU^{\otimes (\bullet +1)} \\
        &\cong THH(ku,\F_p)\otimes_{(THH(MU)\otimes_{MU}\F_p)^{\otimes (\bullet+1)}}\F_p^{\otimes (\bullet+1)} \\
        &=THH(ku,\F_p)\otimes_{THH(MU,\F_p)^{\otimes (\bullet+1)}}\F_p^{\otimes (\bullet+1)}.
    \end{align*}
    Each term is equipped with the Tor filtration
    \begin{equation*}
        \tau_{\geq*}(THH(ku,\F_p))\otimes_{(\tau_{\geq*}THH(MU,\F_p))^{\otimes (\bullet+1)}}(\tau_{\geq*}\F_p)^{\otimes (\bullet+1)}.
    \end{equation*}
    Applying the d\'ecalage to the Tor filtration produces a multiplicative filtration with associated graded
    \begin{equation*}
        THH_*(ku,\F_p)\otimes^{\mathbb{L}}_{THH_*(MU,\F_p)^{\otimes^{\mathbb{L}} (\bullet+1)}}\F_p^{\otimes^{\mathbb{L}} (\bullet+1)}.
    \end{equation*}
    Since $THH_*(MU,\F_p)\cong \Lambda_{\F_p}(\sigma b_i\text{ }|\text{ }i\geq 1)$, see \cite{RognesTHHMU}, the derived tensor product for $\bullet=0$ is
    \begin{align*}
        THH_*(ku,\F_p)\otimes^{\mathbb{L}} _{THH_*(MU,\F_p)}\F_p&\cong \F_p[\sigma^2v_1]\otimes \Lambda(\sigma t_1, \sigma b_1)\otimes^{\mathbb{L}} _{\Lambda(\sigma b_i\text{ }|\text{ }i\geq 1)}\F_p \\
        &\cong \F_p[\sigma^2v_1]\otimes \Gamma(\sigma^2b_i\text{ }|\text{ }i\geq 1 \text{ and }i\neq 1,p-1).
    \end{align*}
    All generators are concentrated in even degrees, so the Tor spectral sequence collapses, possibly with multiplicative extensions. Similarly,
    \begin{align*}
        \F_p\otimes^{\mathbb{L}} _{THH_*(MU,\F_p)}\F_p&\cong \F_p\otimes^{\mathbb{L}} _{\Lambda(\sigma b_i\text{ }|\text{ }i\geq 1)}\F_p \\
        &\cong \Gamma(\sigma^2b_i\text{ }|\text{ }i\geq 1).
    \end{align*}
    The Tor spectral sequence over each term of $THH(ku/MU^{\otimes(\bullet+1)},\F_p)$ collapses by being concentrated in even degrees. Determining the associated graded of the motivic filtration therefore reduces to evaluating the cohomology of the cobar complex associated to the Hopf comodule $THH_*(ku/MU,\F_p)$,
    \begin{equation*}
        \begin{tikzcd}
{THH_*(ku/MU,\F_p)} \arrow[r] & {THH_*(ku/MU^{\otimes 2},\F_p)} \arrow[r] & {THH_*(ku/MU^{\otimes 3},\F_p)} \arrow[r] & \cdots
\end{tikzcd}
    \end{equation*}
    That is:
    \begin{align*}
        \operatorname{Cotor}_{\Gamma(\sigma^2 b_i\text{ }|\text{ }i\geq 1)}(\F_p,\F_p[\sigma^2v_1]&\otimes \Gamma(\sigma^2b_i\text{ }|\text{ }i\geq 1 \text{ and }i\neq 1,p-1)) \\ &\cong \operatorname{Cotor}_{\Gamma(\sigma^2 b_i\text{ }|\text{ }i\geq 1)}(\F_p,\Gamma(\sigma^2b_i\text{ }|\text{ }i\geq 1 \text{ and }i\neq 1,p-1))\otimes \F_p[\sigma^2 v_1] \\
        &\cong \operatorname{Cotor}_{\Gamma(\sigma^2 b_i\text{ }|\text{ }i\geq 1)}(\F_p,\Gamma(\sigma^2 b_i\text{ }|\text{ }i\geq 1)/(\sigma^2 b_1,\sigma^2 b_{p-1}))\otimes \F_p[\sigma^2 v_1] \\
        &\cong \operatorname{Cotor}_{\Gamma(\sigma^2 b_1,\sigma^2 b_{p-1})}(\F_p,\F_p)\otimes \F_p[\sigma^2 v_1] \\
        &\cong \Lambda( \sigma b_1,\sigma b_{p-1})\otimes \F_p[\sigma^2 v_1].
    \end{align*}
    This algebra is isomorphic to $THH_*(ku,\F_p)$, and hence the associated graded collapses. We propose a conversion table \ref{grTHH(ku,Fp)-bidegrees} for the bidegrees of the classes. 
    \begin{figure}[htbp]
        \centering
        \begin{tabular}{c|c|c|c}
        class & stem degree & motivic filtration & Adams weight \\
        $\sigma^2x_{p-1}$ & $2p$ & $p$ & $0$\\
        $\sigma b_1$ & $3$ & $2$ & $1$\\
        $\sigma b_{p-1}$ & $2p-1$ & $p$ & $1$\\
    \end{tabular}
        \caption{$\gr THH(ku,\F_p)$ bidegrees}
        \label{grTHH(ku,Fp)-bidegrees}
    \end{figure}
\end{proof}

\begin{remark}
    Such a filtration with Cotor as the cohomology is called the May-Ravenel spectral sequence, see Sections A.2 and A.3 of \cite{Ravenel_04_green_book} for further details.
\end{remark}
\begin{remark}
    We have so far treated the generators $\sigma^2x_{p-1}$ and $\sigma^2 v_1$ as interchangeable, always writing the latter. Recall that $\sigma^2v_1$ arises from the $V(0)_*THH(\Z_p)$-module structure on $THH_*(ku,\F_p)=V(0)_*THH(ku,\Z_p)$, whereas $\sigma^2x_{p-1}$ is the generator in $THH(ku/MU)$ coming from our redefinition $x_{p-1}=i_Q(v_1)-x_1^{p-1}$ (recall $y_{p-1}=x_{p-1}-x_1^{p-1}$) in $MU_*$. Over $THH(-,\F_p)$, these two generators coincide up to a unit, via the isomorphism (\ref{THH(kuMUFp)}). One therefore identifies the generators of $THH_*(ku,\F_p)$ with those of the cobar complex via $\mu_1=\sigma^2 x_{p-1}$, $\lambda_1=\sigma b_{p-1}$, and $du=\sigma b_1$.
\end{remark}
\begin{remark}
\label{exotic_coeff}
    As we will see and as was done in \cite[Lemma~3.2.7]{Jongwon_Lee_22}, the multiplicative extension of $(\sigma^2x_{p-1})^{p}$ to $\sigma^2v_2$ in $\gr V(1)_*THH(ku)$ is no longer as straightforward as $(\sigma^2v_1)^{p}$ to $\sigma^2v_2$ in $\gr V(1)_*THH(\ell)$.
\end{remark}

\section{Computation of  \texorpdfstring{$\gr V(1)_*THH(ku)$}{grV(1)THH(ku)}}
\label{computationofgrmoV(1)THH(ku)}

In this section we compute $\gr V(1)\otimes THH(ku)$ from the computation of $\gr THH(ku,\F_p)$ carried out above.
\begin{conv}
    For coefficients, in particular for $V(1)$ when $p=3$, we use Definition 6.0.2. from \cite{Hahn_Raksit_Wilson_22}. So consider $\gr V(1)$ is the associated graded of the even filtration for $\Sp/(p,v_1)$ that is associated to the Hopf $MU_*MU$-comodule $MU_*/p,v_1$. 
\end{conv}
Observe the equivalence of $ku$-modules
\begin{equation*}
    V(1)\otimes THH(ku)
    \simeq
    (V(1)\otimes ku)\otimes_{ku}THH(ku).
\end{equation*}
By the Adams splitting of $ku$ into suspensions of $\ell$ and the equivalence $V(1)\otimes\ell\simeq\F_p$, we have an equivalence of underlying spectra
\begin{equation*}
    V(1)\otimes ku
    \simeq
    \bigoplus_{i=0}^{p-2}\Sigma^{2i}\F_p.
\end{equation*}
Moreover, its homotopy groups are given by
\begin{equation*}
    \pi_*(V(1)\otimes ku) \cong \F_p[u]/(u^{p-1}),
\end{equation*}
where $u$ is the image of the Bott class in stem degree $2$. We denote this truncated polynomial module by $P_{p-1}(\tilde{u})$.

\begin{lemma}
The canonical maps
\begin{equation*}
    \gr(V(1)\otimes ku)\otimes_{\gr (ku)}\gr THH(ku)\rightarrow\gr \left(V(1)\otimes THH(ku)\right)
\end{equation*}
\begin{equation*}
    \gr THH(ku)\otimes _{\gr (ku)}\gr (\F_p)\rightarrow\gr THH(ku,\F_p)
\end{equation*}
are equivalences.
\end{lemma}
\begin{conv}
    By motivic filtration on spectrum which is not of the form of $THH$, we mean the even filtration. 
\end{conv}
\begin{proof}
    We follow Lemma 2.31 of \cite{KKO_Angelini_Ausoni_Rognes}. Multiplication by $p$ and $v_1=u^{p-1}$ acts injectively on $MU_*(ku)$ and $MU_*(\Sp)$, respectively, so by \cite{C-motivic_forms} there is an equivalence
    \begin{equation*}
        \gr(V(1))\otimes\gr(ku)\rightarrow \gr (V(1)\otimes ku).
    \end{equation*}
    Multiplication by the Bott class on $MU_*ku$ is also injective, and we view $\F_p$ as a $ku$-algebra via the equivalence $ku/p,u\cong \F_p$. By the same argument, there is an equivalence
    \begin{equation*}
        \gr(ku)\otimes_{\gr(ku)}\gr(\F_p)\rightarrow\gr(ku\otimes_{ku}\F_p).
    \end{equation*}
    These equivalences extend to all $\bullet$ compatibly with the cosimplicial structure, since by (\ref{torfilTHH(ku/MU)}) the homotopy groups are free $ku_*$-algebras:
    \begin{equation*}
        \gr (V(1)\otimes ku)\otimes_{\gr ku} THH(ku/MU^{\bullet+1})\rightarrow \gr(V(1)\otimes THH(ku/MU^{\otimes \bullet+1})),
    \end{equation*}
    \begin{equation*}
        \gr(THH(ku/MU^{\otimes(\bullet+1)}))\otimes_{\gr (ku/MU^{(\bullet+1)})}\gr \F_p\rightarrow\gr THH(ku/MU^{\otimes (\bullet+1)},\F_p).
    \end{equation*}
    Passing to totalisations and using that $\gr V(1)$ is a finite $\gr\Sp$-module and $\gr\F_p$ is a finite $\gr(ku)$-module, one obtains the desired equivalence.
\end{proof}
With the above lemma, we equip $\gr \left(V(1)\otimes THH(ku)\right)$ with the filtration corresponding to the Brun spectral sequence and use it to compute its homotopy groups, see Theorem 1.1 in \cite{Honing}.
\begin{cons}[of Brun spectral sequence]
    We equip the graded spectra $\gr THH(ku)$ and $\gr ku$ with the constant filtration and $\gr (V(1)\otimes ku)$ with Whitehead filtration. Then their Day convolution gives a commutative filtered object,
    \begin{equation*}
        \tau_{\geq \bullet}\left(\gr \left(V(1)\otimes ku\right) \right)\otimes_{\text{const}_\bullet(\gr ku)} \text{const}_\bullet(\gr THH(ku)).
    \end{equation*}
    Its associated graded is
    \begin{equation*}
        P_{p-1}(\tilde{u})\otimes _{\gr ku}\gr THH(ku).
    \end{equation*}
    Since $\tilde{u}$ lies in stem $2$ and ($\bullet$-)filtration degree $1$, the algebra $P_{p-1}(\tilde{u})$ is an $\F_p$-algebra with trivial $\gr ku$-algebra base map, as $\gr ku$ is concentrated in ($\bullet$-)filtration degree $0$, and hence factors through $\F_p$. Thus,
    \begin{align}
        P_{p-1}(\tilde{u})\otimes _{\gr ku}\gr THH(ku)&\cong P_{p-1}(\tilde{u})\otimes_{\F_p}\F_p \otimes _{\gr ku}\gr THH(ku) \nonumber\\
        &\cong P_{p-1}(\tilde{u})\otimes_{\F_p}\gr \F_p\otimes _{\gr ku}\gr THH(ku) \nonumber\\
        &\cong P_{p-1}(\tilde{u})\otimes_{\F_p}\gr THH(ku,\F_p)\nonumber
    \end{align}
    The associated Brun spectral sequence converges to $\gr V(1)_*THH(ku)$ by the previous lemma, with $E_1$-page
    \begin{equation*}
        P_{p-1}(\tilde{u})\otimes _{\F_p}\F_p[\mu_1]\otimes \Lambda(\lambda_1,du),
    \end{equation*}
    where the bidegrees with respect to stem and ($\bullet$-)filtration are
    \begin{equation*}
        |\tilde{u}|=(2,1)\text{, }|\mu_1|=(2p,0)\text{, }|\lambda_1|=(2p-1,0)\text{, and }|du|=(3,0)
    \end{equation*}
\end{cons}

We determine the differential by examining the differential in the motivic cobar complex, which equals $\eta_R - \eta_L=\Psi-\text{Id}$, the right and left units of the Hopf algebroid $(MU_*,\pi_*(MU\otimes_{THH(MU)}MU))$, see Section 3 in \cite{Jongwon_Lee_22} and the discussion around (\ref{THH(kuMUFp)}). These maps correspond to the $THH(ku/MU)$-Hopf comodule map and the identity, respectively. Since $x_{p-1}=i_{Q}(v_1)-x_1^{p-1}$,
\begin{align}
\label{sigmasquaredx_p-1}
    \eta_R(x_{p-1})&=\eta_R(i_Q(v_1)-x_1^{p-1}) \nonumber\\
    &=i_Q\eta_R(v_1)-\eta_R(x_1)^{p-1}\nonumber\\
    &=i_Q(v_1+pt_1)-(x_1+b_1)^{p-1} \\
    &=i_Q(v_1)+pb_{p-1}-x_1^{p-1}+ c b_1 x_1^{p-2}+o(b_1^2) \nonumber\\
    &\text{ }\dot{=}\text{ }x_{p-1}+pb_{p-1}+cb_1x_1^{p-2}+o(b_1^2).\nonumber
\end{align}
The operator $\sigma^2$ commutes with $\eta_R$ and $\eta_L$, see \cite{Bokstedt_THH_Z/p_Z}, and the detailed explanation in \cite{Jongwon_Lee_22}. Working mod $p$, the term involving $b_{p-1}$ vanishes, and applying $\sigma^2$, the term $\sigma^2 b_1$ corresponds to $du$ in higher filtration. Since $du$ is an exterior generator, $(du)^2=0$, and the differential is
\begin{equation*}
    (\psi-\text{Id})(\sigma^2v_1)=d_{2p-2}(\mu_1)\text{ }\dot=\text{ }u^{p-2} du.
\end{equation*}
\begin{theorem}
\label{grV(1)THH(ku)}
    The differential $d_{2p-2}(\mu_1)=u^{p-2}du$, together with the associated graded of the Brun spectral sequence,
    \begin{equation*}
        P_{p-1}(\tilde{u})\otimes\F_p[\mu_1]\otimes\Lambda(\lambda_1,du),
    \end{equation*}
    determines the bigraded homotopy groups of $\gr V(1)_*THH(ku)$, which are isomorphic to
    \begin{equation}
        \F_p[\mu_1^p]\otimes \Lambda(\lambda_1,\mu_1^{p-1} du)\otimes P_{p-1}(u)\oplus \F_p[\mu_1^p]\otimes \Lambda(\lambda_1)\otimes \{u\mu_1^i,\mu_1^j du\text{ } |\text{ }0<i<p,\text{ }0\leq j<p-1\}\otimes P_{p-2}(u).\nonumber
    \end{equation}
    For clarity, we adopt the notation $u\mu_1^i=b_i$, $\mu_1^jdu=a_j$ of Ausoni in \cite[Theorem~9.15]{Ausoni_05}, and set $\mu_1^p=\mu_2$:
\begin{equation*}
    \F_p[\mu_2]\otimes \Lambda(\lambda_1,a_{p-1})\otimes P_{p-1}(u)\oplus \F_p[\mu_2]\otimes \Lambda(\lambda_1)\otimes \{b_i,a_j\text{ } |\text{ }0<i<p,\text{ }0\leq j<p-1\}\otimes P_{p-2}(u).
\end{equation*}
    The algebra structure is given by the same relations as it is in \cite[Definition~9.13]{Ausoni_05}. Following bidegree table \ref{grTHH(ku,Fp)-bidegrees}, see the generators with bidegrees in table \ref{grV(1)THH(ku)-bidegrees}.
    \begin{figure}[htbp]
        \centering
        \begin{tabular}{c|c|c|c}
        class & stem degree & motivic filtration & Adams weight \\
        $\mu_2$ & $2p^2$ & $p^2$ & $0$ \\
        $\lambda_1$ & $2p-1$ & $p$ & $1$ \\
        $a_i$ & $2pi+3$ & $pi+2$ & $1$ \\
        $b_i$ & $2pi+2$ & $pi+1$ & $0$ \\
        $u$ & $2$ & $1$ & $0$   
    \end{tabular}
        \caption{$\gr V(1)_*THH(ku)$ bidegrees}
        \label{grV(1)THH(ku)-bidegrees}
    \end{figure}
\end{theorem}
\begin{remark}
    The spectral sequence used here matches the generalised Brun spectral sequence determined by Höning in Theorem 1.2 of \cite{Honing}.
\end{remark}
\begin{remark}
We wish to identify the polynomial generator $\mu_2$ with an element in the associated graded of the motivic filtration, this time for $V(1)_*THH(ku/MU)$. We follow Lemmas 3.2.6 and 3.2.7 of \cite{Jongwon_Lee_22}. The $\F_p$-algebra $V(1)_*THH(ku/MU)$ is isomorphic, as a module to its $E_\infty$-page computing it, so 
\begin{equation*}
   V(1)_*ku\otimes  \Gamma_{\F_p}(\sigma^2x_2,\ldots)=P_{p-1}(u)\otimes \Gamma(\sigma^2x_2,\ldots,\sigma^2x_{p-1},\ldots).
\end{equation*}
Each generator $\sigma^2 x_i$ is primitive. This holds because the Tor filtration in (\ref{torfilTHH(ku/MU)}) preserves the Hopf algebroid structure, so the coproduct $\Delta(\sigma^2x_i)$ preserves the filtration, forcing it to equal $\sigma^2x_i\otimes 1+1\otimes \sigma^2x_i$, see Proposition 2.2.2 in \cite{Jongwon_Lee_22}. In particular, $\sigma^2x_{p-1}$ is primitive.
\end{remark}

\begin{lemma}
\label{mu2issigma2v2}
    There is a multiplicative extension
    \begin{equation*}
        (\sigma^2x_{p-1})^p=\alpha_0\sigma^2v_2
    \end{equation*}
    in $THH_*(ku/MU)/(p,v_1)$, for some $\alpha_0\in\F_p^\times$.
\end{lemma}
\begin{proof}
    We use the coefficient-elimination argument in Step 6 of the proof of Lemma 3.2.8(f) in \cite{Jongwon_Lee_22}. Since $\sigma^2x_{p-1}$ is primitive in the Hopf algebra $THH_*(ku/MU)$, its $p^{\text{th}}$ power is primitive modulo $p$. By \cite[Proposition 2.2.2]{Jongwon_Lee_22}, we may write
    \begin{equation*}
        (\sigma^2x_{p-1})^p
        =
        \alpha_0\sigma^2v_2+
        \sum_{i=1}^{p^2-3}
        \alpha_i u^i\sigma^2x_{p^2-1-i}
        \text{ mod }p,
    \end{equation*}
    where $\alpha_0\in\F_p^\times$ by \cite[Lemma 3.2.7]{Jongwon_Lee_22}, or by noting it must be nonzero mod $(p,u)$, from before. Reducing modulo $(p,u^{p-1}=v_1)$, it remains to eliminate the coefficients $\alpha_i$ for $1\leq i\leq p-2$. Let $D=\eta_R-\eta_L$ denote the cobar differential. By the right-unit formulas for $x_{p-1}$ and $v_2$, we have
    \begin{equation*}
        D((\sigma^2x_{p-1})^p)
        = D(\sigma^2v_2)
        = 0
        \text{ mod }(p,u^{p-1}=v_1).
    \end{equation*}
    Consequently,
    \begin{equation*}
        \sum_{i=1}^{p-2}
        \alpha_i u^i
        D(\sigma^2x_{p^2-1-i})
        =0
        \text{ mod }(p,u^{p-1}=v_1).
    \end{equation*}

    For $j=p^2-1-i$, where $1\leq i\leq p-2$, the coefficient of $\sigma^2b_j$ in $D(\sigma^2x_j)$ is a unit, and the remaining terms involve only $\sigma^2b_k$ with $k<j$. Hence, by comparing coefficients successively, we obtain $\alpha_i=0$ for all $1\leq i\leq p-2$. The desired
    relation follows.
\end{proof}
\section{Useful Isomorphism and \texorpdfstring{$V(1)_*THH^{tC_p}(ku)$}{V(1)THHtCp(ku)}}
\label{usefulisomorphismandV(1)THHtCp(ku)}

In this section we exploit the key redshift feature of the computation. Let $M$ be an $MU$-module with $S^1$-action, then there is an isomorphism established in Lemma 6.4.2 of \cite{Hahn_Raksit_Wilson_22}:
\begin{equation*}
    M^{tS^1}/[p](t)\cong M^{tC_p},
\end{equation*}
where $[p](t)$ is the $BP$ $p$-series $\sum_{i=0}v_i t^{p^i}$, with $t$ the standard complex orientation of $BP$. This was mentioned for the first time as Lemma 2.1 in \cite{Ando-Morava-Sadofsky_TateCp}, the author thanks John Rognes for pointing out this reference.
\begin{corollary}[\cite{Hahn_Raksit_Wilson_22}~Theorem 6.4.1]
\label{usefuliso}
    For $M=\gr THH(ku)/(p,v_1)$, the $p$-series is $[p](t)=v_2\cdot f$ with $f$ a unit, and so
    \begin{equation*}
        \gr V(1)_*THH^{tC_p}(ku)\cong \gr V(2)_*TP(ku).
    \end{equation*}
\end{corollary}
\begin{proof}
    In Theorem 6.4.1 of \cite{Hahn_Raksit_Wilson_22}, this was proved for $\gr THH(\ell)/p,v_1$. We use the module map
    \begin{equation*}
        \gr THH(\ell)/p,v_1\rightarrow \gr THH(ku)/p,v_1
    \end{equation*}
    with $\sigma^2v_2$ mapping to $\alpha_0\cdot(\sigma^2 x_{p-1})^p$ by Lemma \ref{mu2issigma2v2}. So the $p$-series argument translates directly. 
\end{proof}
\begin{theorem}
\label{THHtC_pku}
    On $V(1)_*$-homology, the Frobenius map $\psi:V(1)_*THH(ku)\rightarrow V(1)_*THH^{tC_p}(ku)$ is given by $\mu_2\mapsto t^{-p^2}$, and has the form
    \begin{align}
        &\F_p[\mu_2]\otimes \Lambda(\lambda_1,a_{p-1})\otimes P_{p-1}(u) \nonumber\\
        &\oplus \F_p[\mu_2]\otimes \Lambda(\lambda_1)\otimes \{b_i,a_j\text{ } |\text{ }0<i<p,\text{ }0\leq j<p-1\}\otimes P_{p-2}(u) \nonumber\\ 
        \longrightarrow &\F_p[t^{\pm p^2}]\otimes \Lambda(\lambda_1,a_1)\otimes P_{p-1}(b_1)\oplus\nonumber\\ &\F_p[t^{\pm p^2}]\otimes \Lambda(\lambda_1)\otimes \{a_1t^{pi},b_1t^{pi}\text{ }|\text{ }0<i<p\}\otimes P_{p-2}(b_1)\nonumber
    \end{align}
\end{theorem}
\begin{proof}
This is Proposition 6.7 in \cite{Ausoni_10}. Recall that we have an  algebra structure on Tate-$C_p$ spectral sequence for $p=3$, with the $E_2$-page
\begin{equation*}
    \F_p[t^{\pm}]\otimes\Lambda(u_1)\otimes V(1)_*THH(ku)
\end{equation*}
The differentials are then $d_{2}(b_i)=(1-i)ta_i$, $d_{2p}(t)=t^{p+1}\lambda_1$, $d_{2p^2}(t^p)=t^{p^2+p}b_1^{p-2}a_1$ and $d_{2p^2+1}(u_1)=t^{p^2}t\mu_2$. For the Frobenius map, we compare with $THH(\ell)^{tC_p}$ in Theorem 6.1.4. of \cite{Hahn_Raksit_Wilson_22} and the map $THH(\ell)\rightarrow THH(ku)$. This forces $\psi$, map $\lambda_1\mapsto\lambda_1$, and $b_1^{p-2}a_1\mapsto b_1^{p-2}a_1$, and $\psi(\mu_2)$ is detected by $t^{-p^2}$. The algebra of $V(1)_*THH(ku)$ and degree reasons force the rest. 
\end{proof}

\begin{remark}
We may identify $V(1)_*THH^{tC_p}(ku)$ with the $\mu_2$-localisation of $V(1)_*THH(ku)$, as in \cite[Proposition~6.7]{Ausoni_10}. Recall the detection $u\mu_1^j=b_j$ and $\mu_1^jdu=a_j$ from Theorem \ref{grV(1)THH(ku)}. With the convention $b_0=u$, the Frobenius map is detected, up to nonzero scalars, by
\begin{align*}
    b_j\mapsto b_1t^{p(1-j)},\\
    a_j\mapsto a_1t^{p(1-j)}.
\end{align*}
In particular, by multiplicativity, we obtain
\begin{align*}
    u^ib_j\mapsto b_1^{i+1}t^{p(i+1-j)},\\
    u^ia_j\mapsto b_1^ia_1t^{p(i+1-j)}
\end{align*}
for the corresponding nonzero classes in Theorem \ref{grV(1)THH(ku)}. In particular, $u^jdu$ is mapped to a nonzero scalar multiple of $b_1^ja_1t^{p(j+1)}$.
\end{remark}

\section{Determining \texorpdfstring{$\gr V(2)_*TC^{-}(ku)$}{grV(2)TC-(ku)} from \texorpdfstring{$\gr V(2)_*TP(ku)$}{gr V(2)TP(ku)}}
\label{determiningV(2)TC-(ku)fromV(2)TP(ku)}

Recall the definition of the motivic filtrations for $TC^{-}$ and $TP$ from Section 2 of \cite{Hahn_Wilson_2020}, where the authors establish good descent properties for the filtrations:
\begin{align}
    \text{fil}_*^{\text{mot,}tS^1}THH(ku)=\text{lim}_{\Delta} \left (\tau_{\geq 2*}\left (THH^{tS^1}(ku/MU^{\otimes( \bullet+1)})\right )\right), \nonumber\\
    \text{fil}_*^{\text{mot,}hS^1}THH(ku)=\text{lim}_{\Delta} \left(\tau_{\geq 2*}\left (THH^{hS^1}(ku/MU^{\otimes( \bullet+1)})\right )\right)\nonumber
\end{align}
The algebraic $t$-Bockstein spectral sequence computing $M^{hS^1}$ is obtained by filtering $M$ via the d\'ecalage of the Postnikov filtration and applying $(-)^{hS^1}$. The $E_1$-page is isomorphic to the cohomology of $BS^1$ (i.e., the group cohomology of $S^1$) with coefficients in $\pi_* M$. Similarly, for the Tate construction with respect to $S^1$, one obtains the Tate cohomology of $S^1$.

In the context of the filtered object $M=\text{fil}_*^{\text{mot,}hS^1}THH(ku)$, one obtains a bifiltered object with associated graded
\begin{align*}
    &\gr THH_*(ku)[t]\implies \gr TC^{-}_*(ku), \\
    &\gr THH_*(ku)[t^{\pm1}]\implies \gr TP_*(ku).
\end{align*}
Strictly speaking, this associated graded is trigraded, we assign the complex orientation $t$, a filtration degree $2$, and the remaining classes live in filtration degree $0$.

To compute $\gr V(2)_*TC^{-}(ku)$ and $\gr V(2)_*TP(ku)$, the associated gradeds are
\begin{align*}
    \gr V(2)_*THH(ku)[t], \\
    \gr V(2)_*THH(ku)[t^{\pm1}].
\end{align*}
Observe that in $V(1)_*THH(ku)$, multiplication by $v_2$ is null. Taking the cofiber therefore introduces an exterior class $\epsilon$ of degree $2p^2-1$. So $\gr V(2)_*THH(ku)\cong\gr V(1)_*THH(ku)\otimes\Lambda(\epsilon)$,

\begin{proposition}
    The differentials for the homotopy Tate-$S^1$ spectral sequence starting with $E_1$-page
    \begin{align*}
       &\Lambda(\lambda_1,a_{p-1},\epsilon)\otimes P_{p-1}(u) \otimes \F_p[t^{\pm1},\mu_2] \\ 
       &\oplus \Lambda(\lambda_1,\epsilon)\otimes \{b_i,a_j\text{ } |\text{ }0<i<p,\text{ }0\leq j<p-1\}\otimes P_{p-2}(u) \otimes \F_p[t^{\pm1},\mu_2]
    \end{align*}
    are
    \begin{enumerate}
        \item $d_2(\epsilon)=\mu_2t$
        \item $d_2(b_i)=(1-i)a_i t$ \text{ for }$i\geq 0$,
        \item $d_{2p}(t)=t^{p+1}\lambda_1$,
        \item $d_{2p^2}(t^p)=t^{p^2+p}b_1^{p-2}a_1$,
    \end{enumerate}
    after which the spectral sequence collapses, leaving the $E_{\infty}$-page as
    \begin{equation*}
        \F_p[t^{\pm p^2}]\otimes \Lambda(\lambda_1,a_1)\otimes P_{p-1}(b_1)\oplus \F_p[t^{\pm p^2}]\otimes \Lambda(\lambda_1)\otimes \{a_1 t^{pi},b_1 t^{pi}\text{ }|\text{ }0<i<p\}\otimes P_{p-2}(b_1).
    \end{equation*}
\end{proposition}
\begin{proof}
    First two differentials comes from the Connes operator action on $V(1)_*THH(ku)$, extended multiplicatively, see Lemma 6.3 in \cite{Ausoni_10}. The other two differentials come from $V(2)_*THH(\ell)$, recalling that $\lambda_2\mapsto b_1^{p-2}a_1\in V(2)_{2p^2-1}THH(ku)$.

    The $E_{2p^2+1}$-page is isomorphic to $V(1)_*THH^{tC_p}(ku)$ as computed in Theorem \ref{THHtC_pku}, in each graded homotopy degree. Hence, there is no room for further differentials, by the useful isomorphism of Corollary \ref{usefuliso}.
\end{proof}
The canonical map $TC^{-}(ku)\rightarrow TP(ku)$, gives us a map $\gr TC^{-}(ku)\rightarrow \gr TP(ku)$. On the $S^1$-fixed point and Tate-$S^1$ spectral sequences, this map is give by $t$-inversion. This detects the differentials, which then apply to the non-inverted class $t$. Hence,
\begin{proposition}
    The differentials for the homotopy fixed points spectral sequence starting with $E_1$-page
    \begin{align*}
       &\Lambda(\lambda_1,a_{p-1},\epsilon)\otimes P_{p-1}(u) \otimes \F_p[t,\mu_2] \\ 
       &\oplus \Lambda(\lambda_1,\epsilon)\otimes \{b_i,a_j\text{ } |\text{ }0<i<p,\text{ }0\leq j<p-1\}\otimes P_{p-2}(u) \otimes \F_p[t,\mu_2]
    \end{align*}
    are
    \begin{enumerate}
        \item $d_2(\epsilon)=\mu_2 t$
        \item $d_2(b_i)=(1-i)a_it$ \text{ for }$i\geq 0$,
        \item $d_{2p}(t)=t^{p+1}\lambda_1$,
        \item $d_{2p^2}(t^p)=t^{p^2+p}b_1^{p-2}a_1$,
    \end{enumerate}
    after which the spectral sequence collapses, leaving the $E_\infty$-page as
    \begin{align*}
        &\F_{p}[t^{p^2},\mu_2]/(t^{p^2}\mu_2)\otimes \Lambda(\lambda_1,a_1)\otimes P_{p-1}(b_1) \\
        &\oplus \F_p[t^{p^2}]\otimes \Lambda(\lambda_1)\otimes P_{p-2}(b_1)\otimes \{a_1t^{p^{i}},b_1t^{p^{i}}\text{ }|\text{ }0<i<p\} \\ 
        &\oplus \F_p[\mu_2]\otimes \Lambda(\lambda_1)\otimes P_{p-2}(b_1)\otimes \{a_1\mu_1^i,b_1\mu_1^{i}\text{ }|\text{ }0<i<p\} \\
        &\oplus P_{p-1}(b_1)\otimes \Lambda(a_1)\otimes\{t^i\lambda_1\text{ }|\text{ }0<i<p\} \\
        &\oplus P_{p-2}(b_1)\otimes \Lambda(\lambda_1)\otimes \{u^i du\text{ }|\text{ }0\leq i<p-1\}\\
        &\oplus \Lambda(\lambda_1)\otimes \{t^{pk}b_1^{p-2}a_1\text{ }|\text{ }0<k<p\}.
    \end{align*}
\end{proposition}
\begin{remark}
    We focus on the last two summands. Recall from Theorem \ref{THHtC_pku} and the remark right below, there is an isomorphism
    \begin{equation*}
        V(1)\otimes THH(ku)[\mu_2^{-1}]\xrightarrow{\cong}V(1)\otimes THH(ku)^{tC_p}
    \end{equation*}
    with $u^idu\mapsto b_1^{i}a_1t^{p(i+1)}$, and hence $b_1^ju^i du=0$ whenever $i+j\geq p-2$. Rewriting the last two summands using this conversion reveals, at least notationally, a hidden multiplicative extension:
    \begin{align*}
        &P_{p-2}(b_1)\otimes\Lambda(\lambda_1)\otimes \{ b_1^{i}a_1t^{p(i+1)} \text{ }|\text{ }0\leq i<p-2\}\\ &\oplus \Lambda(\lambda_1)\otimes \{t^{pk}b_1^{p-2}a_1\text{ }|\text{ }0<k<p\}.
    \end{align*}
    Specifically,
    \begin{equation*}
        b_1^{p-2-j}u^jdu=b_1^{p-2}a_1t^{p(j+1)} \text{ for }0\leq j\leq p-2.
    \end{equation*}
    This extension is deferred for now, as it is more naturally determined once $V(1)_*TC(ku)$ is computed, see Theorem \ref{v_2bocksteinTC(ku)}.
\end{remark}
\section{Computation of \texorpdfstring{$\gr V(1)_*TC(ku)$}{gr V(1)TC(ku)}}
\label{computationofV(2)TC(ku)}
It remains to evaluate the canonical and Frobenius maps and compute their equalizer.

\begin{proposition}
    The canonical map
    \begin{equation*}
        \gr V(2)_* TC^{-}(ku)\xrightarrow{can}\gr V(2)_*TP(ku)
    \end{equation*}
    sends classes of the form $t^{kp^2}\lambda_1^{\epsilon_1}a_1^{\epsilon_2}b_1^{i_1}$, $t^{kp^2}\lambda_1^{\epsilon_1}b_1^{i_2} a_1t^{p^j}$, $t^{kp^2}\lambda_1^{\epsilon_1}b_1^{i_2} b_1t^{p^j}$ to the correspondingly named class in the target, where $k\geq 0$, $\epsilon_1,\epsilon_2\in\{0,1\}$, $0\leq i_1<p-1$, $0\leq i_2<p-2$, and $0<j<p$. It vanishes on all other classes.
\end{proposition}
\begin{proof}
    In determining $\gr V(2)_*TC^{-}(ku)$, we used the canonical map to $\gr V(2)_* TP(ku)$ to detect the differentials before $t$-inversion. Hence, the canonical map is the identity on those classes in the target that are permanent cycles, namely those of the form $t^{kp^2}\lambda_1^{\epsilon_1}a_1^{\epsilon_2}b_1^{i_1}$, $t^{kp^2}\lambda_1^{\epsilon_1}b_1^{i_2} a_1t^{p^j}$, $t^{kp^2}\lambda_1^{\epsilon_1}b_1^{i_2} b_1t^{p^j}$ with $k\geq 0$, $\epsilon_1,\epsilon_2\in\{0,1\}$, $0\leq i_1<p-1$, $0\leq i_2<p-2$, and $0<j<p$.

    It remains to show that it vanishes on all other classes. For the respective bidegrees of these classes, the target in the Tate spectral sequence is empty, the only possibility for non-vanishing is thus a $t$-filtration shift. Equipping the associated gradeds with the $t$-Bockstein filtration and taking its associated graded leaves the target with only classes of the form $P_{p-1}(b_1)\otimes \Lambda(\lambda_1,a_1)$, which do not have sufficiently high filtration degree for such a shift.
\end{proof}
\begin{remark}
    Alternatively one can detect classes $t^i\lambda_1$ and $t^{ip}b_1^{p-2}a_1$ for $0<i<p$ in $V(2)_*\gr TC^{-}(\ell)$, and these vanish under the canonical map to $\gr V(2)_*TP(\ell)$ by Corollary 6.5.2 in \cite{Hahn_Raksit_Wilson_22}. Then use the commutative square
    \begin{equation*}
        \begin{tikzcd}
\gr V(2)TC^{-}(\ell) \arrow[r, "can"] \arrow[d] & \gr V(2)TP(\ell) \arrow[d] \\
\gr V(2)TC^{-}(ku) \arrow[r, "can"]             & \gr V(2)TP(ku)            
\end{tikzcd}
    \end{equation*}
    The classes $u^idu$ vanish under such canonical map with $\Z_p$, instead of $\ell$, by Proposition 10.9 in \cite{Bokstedt&MadsenTCZp}. Then, the algebra structure over $\F_p[b_1]$, determines the rest. 
\end{remark}

\begin{proposition}
    The Frobenius map
    \begin{equation*}
        \gr V(2)_*TC^{-}(ku)\xrightarrow{\psi} \gr V(2)_*TP(ku)
    \end{equation*}
    sends classes of the form $\mu_2^k\lambda_1^{\epsilon_1}a_1^{\epsilon_2}b_1^{i_1}$, $\mu_2^{k}\lambda_1^{\epsilon_1}b_1^{i_2} a_1\mu_1^{j}$, $\mu_2^{k}\lambda_1^{\epsilon_1}b_1^{i_2} b_1\mu_1^{p+j}$ to an $\F_p^{\times}$-multiple in the target of the classes $t^{-kp^2}\lambda_1^{\epsilon_1}a_1^{\epsilon_2}b_1^{i_1}$, $t^{-(k+1)p^2}\lambda_1^{\epsilon_1}b_1^{i_2} a_1t^{p^2(p-j)}$, $t^{-(k+1)p^2}\lambda_1^{\epsilon_1}b_1^{i_2} b_1t^{p^2(p-j)}$, where $k\geq 0$, $\epsilon_1,\epsilon_2\in\{0,1\}$, $0\leq i_1<p-1$, $0\leq i_2<p-2$, and $0<j<p$. It vanishes on all other classes.
\end{proposition}
\begin{proof}
    The proof follows the approach of Corollary 6.6.1 in \cite{Hahn_Raksit_Wilson_22}. The Frobenius map fits into (and factors through) the following commutative diagram:
\begin{equation*}
    \begin{tikzcd}
{\gr TC^{-}(ku)/p,v_1,v_2} \arrow[r, "\psi"] \arrow[d, "f"] & {\gr TP(ku)/p,v_1,v_2} \arrow[d, "g"] \\
{\gr THH(ku)/p,v_1} \arrow[r, "\psi"]                       & {\gr THH^{tC_p}(ku)/p,v_1,}
    \end{tikzcd}
\end{equation*}
    where $f$, the edge homomorphism, is an isomorphism on the $0$-line of the homotopy fixed point spectral sequence. The horizontal maps are the respective Frobenii maps, and $g$ is the useful isomorphism map. The map $f$ vanishes on all classes of the form not listed above, and the isomorphism $g$ together with the Tate-$C_p$ Frobenius map determines the non-trivial images. Note $g$ is where we gain `up to an $\F_p^{\times}$-multiple'.
\end{proof}
\begin{remark}
    Taking the equalizer of the two maps above yields $\gr V(2)_*TC(ku)$. The equalizer however requires that the $\F_p^{\times}$-multiple from previous proposition to be determined. In the proof of \cite[Corollary~6.6.1.]{Hahn_Raksit_Wilson_22}, this was determined using the fact that Ausoni-Rognes in \cite[Proposition~2.8.]{Ausoni_02} found that these elements live in these degrees in $TC(\ell)$ and so $\psi(\lambda_1)=\lambda_1=can(\lambda_1)$ and $\psi(\lambda_2)=\lambda_2=can(\lambda_2)$. Similarly for us, Ausoni in \cite[Definition 3.2.~and~Lemma 4.4.]{Ausoni_10} determined that the class $b_1$ lives in $TC(ku)$. The detection from $V(1)_*\Sigma^{\infty}_{+}K(\Z,3)$ works the same for prime $3$. So using the map $TC(\ell)\rightarrow TC(ku)$ with  $\lambda_2\mapsto b_1^{p-2}a_1$, we can detect these classes in $TC(ku)$. The rest follows as the Frobenius is graded ring map. 
\end{remark}
\begin{theorem}
    The mod $(p,v_1,v_2)$ syntomic cohomology of $ku$ is a finite $\F_p$-vector space isomorphic to
    \begin{align*}
        &P_{p-1}(b_1)\otimes \Lambda(\lambda_1,a_1,\partial) \\
        &\oplus P_{p-1}(b_1)\otimes \Lambda(a_1)\otimes \{t^i\lambda_1\text{ }|\text{ }0<i<p\} \\
        &\oplus P_{p-1}(b_1)\otimes \Lambda(\lambda_1)\otimes \{u^i du,\, t^{p^2-p} b_1^{p-2}a_1\text{ }|\text{ }0\leq i<p-2\}.
    \end{align*}
\end{theorem}
\begin{proof}
    We calculate the kernel and cokernel of $\pi_*(can-\psi)$.
\end{proof}
See figure \ref{grV(2)TC(ku)class} for the case $p=3$ with classes of $\gr V(2)_*TC(ku)$ in bidegree stem and Adams weight. 
\begin{theorem}
\label{v_2bocksteinTC(ku)}
    The $v_2$-Bockstein spectral sequence converging to mod $(p,v_1)$ syntomic cohomology of $ku$ collapses with no differentials. There are multiplicative extensions of the form $v_2=-\alpha_0b_1^{p-1}$ and $b_1^{p-2-j}u^jdu=b_1^{p-2}a_1t^{p(j+1)}$ for $0\leq j\leq p-2$. Thus $\gr V(1)_*TC(ku)$ is a finitely generated $\F_p[b_1]$-module isomorphic to
    \begin{align}
        &\F_p[b_1]\otimes \Lambda(\lambda_1,a_1,\partial) \nonumber\\
        &\oplus \F_p[b_1]\otimes \Lambda(a_1)\otimes \{t^i\lambda_1\text{ }|\text{ }0<i<p\} \nonumber\\
        &\oplus \F_p[b_1]\otimes \Lambda(\lambda_1)\otimes \{u^i du,\, t^{p^2-p} b_1^{p-2}a_1\text{ }|\text{ }0\leq i<p-2\}\nonumber
    \end{align}
\end{theorem}
\begin{proof}
    We claim that the collapse of $v_2$-Bockstein spectral sequence follows directly from the bidegree considerations. Recall that the Bockstein differentials are always of the form $d_r(x)=v_2^ry$ for $r\geq 1$. The differential increases the Adams weight by $1$ and decreases the stem by $-1-r|v_2|$. So taking the maximal possible stem in weight $w$ and applying a $d_r$-differential must hit a class in weight $w+1$ that is at most in the lowest possible stem.

    In weight $0$, the maximal stem is represented by class $b_{1}^{p-2}$ of degree $(2p+2)(p-2)$. Suppose this class holds $d_1$ differential, we have $(2p+2)(p-2)-1-2p^2+2=-2p-3$, which is lower than the lowest stem class in weight $1$, represented by $\partial$ of degree $-1$. 
    
    In weight $1$, the maximal stem is represented by class $b_1^{p-2}a_1$ of degree $2p^2-1$. Suppose this class holds $d_1$ differential, we have $2p^2-1-1-(2p^2-2)=0$, which is lower than the lowest stem class in weight $2$, represented by $\partial\lambda_1$ with degree $2p-2$. 

    At last, in weight $2$, the maximal stem is represented by class $b_1^{p-2}a_1\lambda_1$ of degree $2p^2+2p-2$. With $d_1$ differential, we have $2p^2+2p-2-(2p^2-2)-1=2p-1$, which is lower than the lowest stem class in weight $3$, represented by $\partial \lambda_1a_1$ with degree $4p+1$. 

    There are no weight $4$ classes to hold a differential from weight $3$ and so we are done. One concludes that $\gr V(1)_*TC(ku)$ is isomorphic to
    \begin{align}
        &\F_p[v_2]\otimes P_{p-1}(b_1)\otimes \Lambda(\lambda_1,a_1,\partial) \nonumber\\
        &\oplus \F_p[v_2]\otimes P_{p-1}(b_1)\otimes \Lambda(a_1)\otimes \{t^i\lambda_1\text{ }|\text{ }0<i<p\} \nonumber\\
        &\oplus \F_p[v_2]\otimes P_{p-1}(b_1)\otimes \Lambda(\lambda_1)\otimes \{u^i du,\, t^{p^2-p} b_1^{p-2}a_1\text{ }|\text{ }0\leq i<p-2\}\nonumber
    \end{align}

    Regarding the multiplicative extension $b_1^{p-1}=-\alpha_0v_2$, this was first established with $\alpha_0=1$, in Theorem 7.9 of \cite{Ausoni_10}. By looking at weight zero part of $\gr V(1)_*TC(ku)$, we have a short exact sequence 
    \begin{equation*}
        \F_p\{1\}=\text{gr}^0_{\text{mot}}V(1)_0TC(ku)\xrightarrow{v_2}\text{gr}^{p^2-1}_{\text{mot}}V(1)_{2p^2-2}TC(ku)\rightarrow\text{gr}^{p^2-1}_{\text{mot}}V(2)_{2p^2-2}TC(ku)=0
    \end{equation*}
    Hence, $\text{gr}^{p^2-1}_{\text{mot}}V(1)_{2p^2-2}TC(ku)\cong \F_p$ and so $b_1^{p-1}=cv_2$ with $c\in\F_p$. We show that $c=-\alpha_0$ from Lemma \ref{mu2issigma2v2}, where $\alpha_0\in\F_p^{\times}$. Consider the following linear map $\rho$ induced from the canonical equalizer map $TC\rightarrow TC^{-}$,
    \begin{equation*}
        \begin{tikzcd}
\text{gr}^{(*)}_{\text{mot}}V(1)_{(2*)}TC(ku) \arrow[r] \arrow[rd, "\rho:="'] & {H^{0}\left(THH_{(2*)}(ku/MU^{(\bullet +1)})^{hS^1}/(p,v_1)\right)} \arrow[d, hook] \\
                                                                              & V(1)_{(2*)}THH(ku/MU)^{hS^1}:=C                                                      
\end{tikzcd}
    \end{equation*}
    where the middle-term is the zeroth cohomology of the cobar complex of the motivic filtration, and let us denote the last term as $C$. Under this composition, denote $B$ as image of $b_1$ and $V$ as image of $v_2$. Furthermore, $C$ is filtered via the skeletal filtration of $BS^1=\C P^{\infty}$ with associated graded $C[t]$, which collapses since $C$ is concentrated in even degrees. Denote $U$ as the image of the $MU$-class $x_1$ with $U\equiv u$ mod $tC$. Similarly, we denote lifts of $\sigma^2x_{p-1}$ and $\sigma^2 v_2$ as $X$ and $Q$ in $C$, respectively. Hence, Lemma \ref{mu2issigma2v2} lifts to equation 
    \begin{equation*}
        X^p=\alpha_0Q \text{ mod }tC
    \end{equation*}

    Recall the detection Lemma A.4.1. in \cite{Hahn_Wilson_2020}, in our notation we have
    \begin{equation*}
        V\equiv tQ \text{ mod } t^2C    
    \end{equation*}
    Notice that $v_2$ was defined as $i_Q(v_2)-\beta_2x_1^{p^2-1}$, but this does not change the equation above as $U^{p^2-1}=(U^{(p-1)})^{{p+1}}\equiv t^{p+1}Z^{p+1}\in t^{p+1}C\subset t^2C$. Similarly, $x_{p-1}$ was defined as $i_Q(v_1)-x_1^{p-1}$, and since $v_1=0$ in $C$, then 
    \begin{equation*}
        U^{p-1}\equiv -tX \text{ mod } t^2C    
    \end{equation*} 
    Recall that $b_1$ was detected by $u\sigma^2x_{p-1}$ in the mod $p$, $v_1$ motivic filtration for $THH$, and so we have 
    \begin{equation*}
        B=UX\text{ mod }tC\implies B=UX+tH\text{ for some }H\in C
    \end{equation*}
    We compute that
    \begin{align*}
        B^{p-1}&\equiv U^{p-1}X^{p-1}+(p-1)tU^{p-2}X^{p-2}H\text{ mod }t^2C \\
        &\equiv-tX^p+(p-1)tU^{p-2}X^{p-2}H\text{ mod }t^2C \\
        &\equiv -\alpha_0tQ+(p-1)tU^{p-2}X^{p-2}H\text{ mod }t^2C \\
        &\equiv -\alpha_0V+(p-1)tU^{p-2}X^{p-2}H \text{ mod }t^2C \\
    \end{align*}
    Substituting back $B=\rho(b_1)$ and $V=\rho(v_2)$, we have 
    \begin{align}
        \rho(b_1^{p-1})=\rho(b_1)^{p-1}=B^{p-1}&\equiv-\alpha_0V=-\alpha_0\rho(v_2)=\rho(-\alpha_0v_2)\text{ mod }tC \nonumber \\
        \rho(b_1^{p-1}+\alpha_0v_2)&\equiv 0\text{ mod }tC\nonumber
    \end{align}
    The kernel of $\rho$ are classes in the image of the connecting homomorphism $\partial$, sitting in the long exact sequence. Since $v_2$ is in stem $2p^2-2$ and weight $0$, the classes in kernel are of the form $\partial x$, with $x$ living in bidegrees $(2p^2-1,-1)$. But no such class exists, and so we get
    \begin{equation*}
        b_1^{p-1}=-\alpha_0v_2
    \end{equation*}

    Now, for the last multiplicative extension. By Theorem 6.0.4 in \cite{Hahn_Raksit_Wilson_22}, $\gr V(1)_*TC(\ell)$ is also finitely generated as an $\F_p[v_2]$-module and that the $v_2$-Bockstein spectral sequence also collapses. There is a canonical map
    \begin{align}
        \gr V(2)_*TC(\ell)&\rightarrow \gr V(2)_*TC(ku),  \nonumber\\
        \partial^{\epsilon_1} t^d\lambda_1&\mapsto \partial^{\epsilon_1} t^d\lambda_1, \nonumber\\
        \partial^{\epsilon_1} t^{pd}\lambda_2&\mapsto \partial^{\epsilon_1} t^{pd}b_1^{p-2}a_1\nonumber
    \end{align}
       where $0\leq d<p$ and $\epsilon_1\in\{0,1\}$. For the extension $b_1^{p-2-j}u^jdu=b_1^{p-2}a_1t^{p(j+1)}$ for $0\leq j\leq p-2$, we use this map. The two classes have the same Adams weight, and stem degrees $2p^2-2p-2pj-1$. The other remaining class in this bidegree, is $b_1^{p-2-j}t^{p-2-j}\lambda_1$. When detecting the classes from the map $\gr V(1)_*TC(\ell)$, we have $b_1^{p-2-j}t^{p-2-j}\lambda_1\neq b_1^{p-2}a_1t^{p(j+1)}$. So by dimension argument $b_1^{p-2-j}u^jdu$ is up to unit isomorphic to $b_1^{p-2}a_1t^{p(j+1)}$.
\end{proof}
\begin{corollary}
\label{motivicsscollapseTC}
    Let $p\geq 3$, so that $V(1)=\Sp/(p,v_1)$ exists as a spectrum.
    Then the motivic spectral sequence converging to $V(1)_*TC(ku)$
    collapses at the $E_2$-page.
\end{corollary}
\begin{proof}
    We follow the bidegree argument of \cite[Corollary 1.3.3]{Hahn_Raksit_Wilson_22}. By Theorem \ref{v_2bocksteinTC(ku)}, the motivic associated graded is a free $\F_p[b_1]$-module, where $b_1$ has Adams weight zero. Its classes are concentrated in weights $0,1,2,3$, with even stems in weights $0,2$ and odd stems in weights $1,3$. Since a $d_r$-differential decreases the stem by one and increases the Adams weight by $r$, parity considerations show that the only possible differential is a $d_3$ from weight zero to weight three.

    The weight-zero classes are $b_1^m$, with $|b_1|=2p+2$, while the weight-three classes are $b_1^k\partial\lambda_1a_1$, with $|\partial\lambda_1a_1|=4p+1$. Such a differential would require 
    \begin{equation*}
        (m-k)(2p+2)=4p+2,
    \end{equation*} 
    which is impossible. Hence the spectral sequence collapses.
\end{proof}

\begin{remark}
    For $p\geq 5$, the spectrum $V(1)$ admits a $v_2$-self-map, and the collapse implies that $V(1)_*TC(ku)$ is a free $\F_p[v_2]$-module. Using the multiplicative structure on $V(1)$ and a lift of $b_1$, one also obtains a free $\F_p[b_1]$-module structure. At $p=3$, only $v_2^9$ is a self-map of $V(1)$. Thus $V(1)_*TC(ku)$ is a free $\F_3[v_2^9]$-module, where the action of $v_2^9$ is detected in the associated graded by $-\alpha_0b_1^{18}$, for $\alpha_0\in\F_p^{\times}$.
\end{remark}
\begin{remark}
    For completeness, we note that the height-two telescope conjecture holds for $TC(ku)$. In particular, the natural map
    \begin{equation*}
        L_2^f TC(ku)\longrightarrow L_2 TC(ku)
    \end{equation*}
    is an equivalence. Indeed, Hahn-Raksit-Wilson prove the corresponding result for $TC(\ell)$ in \cite[Theorem 6.6.4]{Hahn_Raksit_Wilson_22}. The map of $\E_\infty$-rings $\ell\to ku$ induces $TC(\ell)\to TC(ku)$, making $TC(ku)$ a $TC(\ell)$-module. Since both localizations are smashing, the equivalence for $TC(\ell)$ implies the same for all its modules.
\end{remark}
Last result is the mod $(3,v_1)$ homotopy groups of algebraic K-theory of $3$-completed connective complex K-theory. This completes Theorem 8.1. in \cite{Ausoni_10} for the case $p=3$. 
\begin{theorem}
    There is an isomorphism of $\F_3[b_1^{18}]$-modules
    \begin{equation*}
        \begin{aligned}
            V(1)_*K(ku^\wedge_{3})\cong \F_3[b_1^{18}]\otimes \left[ \bigoplus_{i=0}^{17}\Sigma^{8i} \left(  
            \begin{aligned}
                &\Lambda(\lambda_1,a_1)\oplus \F_3\{\partial\lambda_1,\partial a_1,\partial b_1,\partial\lambda_1a_1\}\\
                &\oplus \Lambda(a_1)\otimes \F_3\{t\lambda_1,t^2\lambda_1\}\\
                &\oplus \Lambda(\lambda_1)\otimes \F_3\{du,t^6b_1a_1\}
            \end{aligned}
            \right)
            \right]\oplus \F_3\{s\}.
        \end{aligned}
    \end{equation*}
    Here $|b_1^{18}|=144$, and its action is induced
    by the appropriate scalar multiple of the
    $v_2^9$-self-map of $V(1)$, as detected by
    the relation $b_1^2=-\alpha_0v_2$ in the
    motivic associated graded.
    
    The degree of the generators is given by $|\partial|=-1$, $|\lambda_1|=5$, $|a_1|=9$, $|du|=3$, $|t|=-2$, and $|s|= 3$. The class $s$ is annihilated by $b_1^{18}$. In particular, the free part has rank $288$ over $\F_3[b_1^{18}]$.
    
    The classes $1$, $du$, $\lambda_1$, $b_1$, and $a_1$ have B\"okstedt traces $1$, $du$, $\lambda_1$, $b_1$, and $a_1$, respectively.
\end{theorem}
\begin{proof}
    The proof follows the argument of \cite[Theorem~8.1]{Ausoni_10}. By \cite[Theorem~D]{hesselholt-madsen}, the cyclotomic trace identifies $K(\Z_3)^\wedge_3$ with the connective cover of $TC(\Z_3)^\wedge_3$. Since the only nonzero negative homotopy group of $TC(\Z_3)^\wedge_3$ is $\pi_{-1}$, equivalent to $\Z_3$, we obtain a cofiber sequence
    \begin{equation*}
    K(\Z_3)^\wedge_3
    \rightarrow TC(\Z_3)^\wedge_3
    \rightarrow \Sigma^{-1}\Z_3.
    \end{equation*}
    The canonical map $ku_3^\wedge\to \Z_3$ induces an isomorphism on $\pi_0$. The Dundas-Goodwillie-McCarthy theorem \cite{dundas_goodwillie_mccarthy}, therefore gives a pullback, equivalently a pushout square after $3$-completion,
    \begin{equation*}
    \begin{tikzcd}
    K(ku_3^\wedge)^\wedge_3
        \arrow[r] \arrow[d]
        & TC(ku_3^\wedge)^\wedge_3
        \arrow[d]\\
    K(\Z_3)^\wedge_3
        \arrow[r]
        & TC(\Z_3)^\wedge_3.
    \end{tikzcd}
    \end{equation*}
    Its horizontal cofibers are equivalent, hence
    \begin{equation*}
    K(ku_3^\wedge)^\wedge_3
    \rightarrow TC(ku_3^\wedge)^\wedge_3
    \rightarrow \Sigma^{-1}\Z_3
    \end{equation*}
    is a cofiber sequence. We have $V(1)_*\Sigma^{-1}\Z_3
    \cong \F_3\{\partial,\epsilon\}$, where $|\partial|=-1$, $|\epsilon|=4$, and the primary $v_1$-Bockstein satisfies $\beta_{1,1}(\epsilon)=\partial$. The class $\partial$ is the image of $\partial\in V(1)_{-1}TC(ku_3^\wedge)$, while $\epsilon$ maps under the connecting homomorphism to $s\in V(1)_3K(ku_3^\wedge)$. The $v_2^9$-self-map acts trivially on $V(1)_*\Sigma^{-1}\Z_3$ for degree reasons, so $b_1^{18}s=0$. 
    
    Combining the resulting long exact sequence with our computation of $V(1)_*TC(ku_3^\wedge)$ gives the stated graded module decomposition.
\end{proof}
    
\begin{figure}[p]
\centering
\begin{sseqdata}[
    name = V2TCkuclasses,
    x range={-1}{22},
    y range={0}{3},
    xscale = 1,
    yscale = 2,
    x label = {stem degree},
    y label = {Adams weight},
    range check off
]
    \class["1" left, red, rectangle](0,0)

    \class["t^2\lambda_1" below, red, rectangle](1,1)
    \class["a_1 t^2\lambda_1" above](10,2)
    \class["b_1 t^2\lambda_1" above](9,1)
    \class["b_1 a_1 t^2\lambda_1" below, red, rectangle](18,2)

    \class["t\lambda_1" below, red, rectangle](3,1)
    \class["a_1 t\lambda_1" above](12,2)
    \class["b_1 t\lambda_1" above](11,1)
    \class["b_1a_1 t\lambda_1" above, red, rectangle](20,2)

    \class["b_1" left](8,0)
    \class["a_1" below](9,1)
    \class["a_1 b_1" below, red, rectangle](17,1)

    \class["\partial" below, red, rectangle](-1,1)
    \class["\partial\lambda_1" above, red, rectangle](4,2)
    \class["\partial\lambda_1 a_1" above](13,3)
    \class["\partial b_1\lambda_1" below](12,2)

    \class["\partial a_1" below](8,2)
    \class["\partial b_1 a_1" below, red, rectangle](16,2)
    \class["\partial b_1 a_1 \lambda_1" above, red, rectangle](21,3)
    \class["\partial b_1" below](7,1)

    \class["\lambda_1" below, red, rectangle](5,1)
    \class["a_1 \lambda_1" above](14,2)
    \class["b_1 \lambda_1" above right](13,1)
    \class["b_1 a_1 \lambda_1" above, red, rectangle](22,2)

    \class["du" above](3,1)
    \class["b_1 du" below, red, rectangle](11,1)
    \class["\lambda_1 du" above](8,2)
    \class["b_1 \lambda_1 du" above, red, rectangle](16,2)

    \class["udu" above, red, rectangle](5,1)
    \class["b_1 udu" below right](13,1)
    \class["\lambda_1 udu" below, red, rectangle](10,2)
    \class["b_1 \lambda_1 udu" above](18,2)
\end{sseqdata}%
\begin{adjustbox}{
    angle=90,
    max totalsize={\textwidth}{0.85\textheight},
    center
}
    \printpage[name=V2TCkuclasses, grid=chess]
\end{adjustbox}
\caption{$\gr V(2)_*\text{TC}(ku)$ for $p=3$ with rectangular classes in red coming from $\gr V(2)_*TC(\ell)$}
\label{grV(2)TC(ku)class}
\end{figure}

\newpage

\bibliographystyle{alpha}
\bibliography{references}
\end{document}